\documentclass[12pt]{article}
\usepackage{styleset}

\usepackage{amsfonts}
\usepackage{amsthm}
\usepackage{latexsym, amssymb, bbm}
\usepackage{xcolor}
\usepackage{graphicx}
\usepackage{amsmath}
\usepackage{enumerate}
\usepackage[all]{xy}
\usepackage[margin=1.1in]{geometry}
\usepackage[mathscr]{eucal}
\usepackage{latexsym, amssymb, bbm, mathrsfs,mathabx}
 \usepackage{caption} \usepackage{subcaption}
\usepackage{amscd}

\usepackage{amsmath,amsthm,amsfonts,amssymb,graphicx,psfrag}
\usepackage{color}

\usepackage{hyperref}
\hypersetup{
	backref,colorlinks=true,linkcolor=blue,citecolor=blue,urlcolor=blue,citebordercolor={0 0 1},urlbordercolor={0 0 1},linkbordercolor={0 0 1}}

\usepackage{tikz}

\newtheorem{thm}{Theorem}[section]
\newtheorem{theorem}[thm]{Theorem}

\newtheorem{prop}[thm]{Proposition}

\newtheorem{lemma}[thm]{Lemma}

\newtheorem{rmk}[thm]{Remark}

\newtheorem{defn}[thm]{Definition}
\newtheorem{definition}[thm]{Definition}
\newtheorem{corr}[thm]{Corollary}

\newtheorem{example}[thm]{Example}

\theoremstyle{definition}

\DeclareMathOperator{\sign}{sign}
\DeclareMathOperator{\ind}{ind}

\newcommand{\bdf}{\begin{defn}}
\newcommand{\edf}{\end{defn}}

\newcommand{\bthm}{\begin{thm}}
\newcommand{\ethm}{\end{thm}}

\newcommand{\blem}{\begin{lemma}}
\newcommand{\elem}{\end{lemma}}

\newcommand{\bcor}{\begin{corr}}
\newcommand{\ecor}{\end{corr}}

\newcommand{\bprop}{\begin{prop}}
\newcommand{\eprop}{\end{prop}}

\newcommand{\brmk}{\begin{rmk}}
\newcommand{\ermk}{\end{rmk}}

\newcommand{\bpf}{\begin{proof}}
\newcommand{\epf}{\end{proof}}

\newcommand{\bex}{\begin{example}}
\newcommand{\eex}{\end{example}}

\numberwithin{equation}{section}

\def\C{\mathbb{C}}

\def\R{\mathbb{R}}
\def\Z{\mathbb{Z}}

\def\CP{\mathbb{CP}}

\def\cD{\mathcal{D}}

\def\cS{\mathcal{S}}

\def\xkm2{\overline{X}_{k-2}}

\usepackage{todonotes}
\usetikzlibrary{cd}

\tikzset{graphnode/.style={draw,circle,inner sep=0pt,minimum size=1.5mm,fill}}

\title{Infinitely many exotic involutions on $ S^2\times S^2$}
\date{\today}
\author{Jie Min}

\AtEndDocument{\bigskip{\footnotesize
		\textsc{Hetao Institute for Mathematics and Interdisciplinary Sciences, Shenzhen, China} \par
		\textit{E-mail address}: \texttt{jiemin.geometry@gmail.com} \par
		
}}

\begin{document}

\maketitle

\begin{abstract}
	We construct infinitely many smooth involutions on the standard $S^2\times S^2$, which have the same homological action, the same fixed point set and are all topologically conjugate but not pairwise smoothly conjugate. They arise as deck involutions of double covers of $\CP^2$ branched along locally knotted conics and are distinguished using real Seiberg-Witten theory. 
\end{abstract}


\section{Introduction}

Let $ M=S^2\times S^2$ with its standard smooth structure. It is a double cover branched along the smooth conic $ C$ in $ \CP^2$. The deck transformation for this double cover is exactly the involution exchanging the two factors $ s(x,y)=(y,x)$, fixing the diagonal $ \operatorname{Fix}(s)=\Delta$. Denote by $ A=[S^2\times pt]$ and $ B=[pt\times S^2]$ the two standard generators of $ H_2(M;\Z)$.

Let $ K_*=K_{A_{-3}}\subset S^4$ be the Cappell-Shaneson $ 2$-knot considered by Kang, Park and Taniguchi \cite{KPT}. For $ n\ge 0$, consider the connected sum of the pair $ (\CP^2,C)$ with $ n$ copies of $ (S^4, K_*)$.
Denote the resulting sphere in $ \CP^2$ by $ C_n:=C\# nK_*$. Let $ \Sigma_2(\CP^2,C_n)$ be the double cover branched along $ C_n$ and $ \sigma_n$ be the deck involution.

\begin{theorem}\label{thm:main}
  For each $ n\ge 0$, $ C_n$ is topologically ambient isotopic to $ C$ in $ \CP^2$ and there are orientation-preserving diffeomorphisms $ \Sigma_2(\CP^2,C_n)\cong S^2\times S^2$ under which the deck transformations $\sigma_n$ are smooth orientation-preserving involutions satisfying the following properties.
  \begin{enumerate}
    \item $ \sigma_0=s$, and each $ \sigma_n $ is conjugate to $ s$ by a homeomorphism. $ \sigma_n$ is not conjugate to $ \sigma_k$ by any diffeomorphism for $ n\neq k$.
    \item The homological action of each $ \sigma_n$ interchanges $ A,B\in H_2(M;\Z)$, and its fixed point set $ \operatorname{Fix}(\sigma_n)=\Delta$.
    \item The absolute value of its real Seiberg-Witten degree $ \cD(M,\sigma_n) =3^n$. For $ n>0$, no $ \sigma_n$-invariant metric has positive scalar curvature.
  \end{enumerate}
\end{theorem}

Miyazawa \cite[Theorem~4.42]{Miyazawa} considered the same construction with the roll spin of the $ (-2,3,7)$-pretzel knot in $ S^4$. To construct involutions, we must also identify the smooth type of the branched covers with $ S^2\times S^2$, which seems a bit difficult when knotting the conic with this roll-spun knot. Instead we choose $ K_*$ because its double branched cover is diffeomorphic to $ S^4$. The topological ambient isotopy follows from Conway-Orson's work on $ \Z_2$-spheres in $ \CP^2$ \cite{ConwayOrson-Z2} and their real Seiberg-Witten degrees are computed using Baraglia's connected sum formula \cite[Theorem~1.11]{Baraglia-realSW}.

Baraglia \cite{Baraglia-realSW} constructed exotic involutions on the equivariant blow-ups of a large class of 4-manifolds with involutions. Jo and Tagliente \cite{JT} used the roll-spun $ (-2,3,7)$-pretzel knot to construct exotic involutions for certain non-spin 4-manifolds whose fixed surfaces have simply-connected complements. We would like to remark here that one can extend their results to a class of spin manifolds using the Cappell-Shaneson knot $ K_*$, which will appear in a forthcoming work.

\paragraph{Acknowledgement}
The author would like to thank Wenzhao Chen for introducing to him this question on finding exotic involutions of $ S^2\times S^2$. The author would also like to thank Jin Miyazawa for answering many questions about real Seiberg-Witten theory during the 2025 Georgia topology conference.

\paragraph{Disclosure on the use of AI}
We used ChatGPT Astra 6.2 to investigate how to adapt Miyazawa's construction by locally knotting the conic with the Cappell-Shaneson knot studied by Kang, Park and Taniguchi. We also used it to identify relevant results in the literature and to develop the proof of Theorem 1.1.

ChatGPT Astra 6.2 prepared an initial draft of the paper based on our conversations. We rewrote Section 1 and 5, added Section 2 and only slightly modified Sections 3 and 4. We take full responsibility for the mathematical contents.

\section{Cappell-Shaneson 2-knots}
We recall the construction of the Cappell-Shaneson $2$-knot $K_*$ following Kang-Park-Taniguchi \cite[Section~4.1]{KPT}. 
Let $A\in\mathrm{SL}(3,\mathbb Z)$ satisfy $\det(I-A^2)=\pm1$. In the mapping torus $ X_A$ of $A\colon T^3\to T^3$, the origin traces out a section $ \gamma_A$ and we have a double cover $ (X_{A^2}, \gamma_{A^2})\to (X_A,\gamma_A)$. 
Choose the unique $ Z_2$-equivariant framing $ \mu_0$ of the section $ \gamma_{A^2}$ and replace its neighborhood $S^1\times D^3$ by $D^2\times S^2$ to get the Cappell-Shaneson homotopy sphere $ \cS_{A^2,\mu_0}$. The deck transformation on $ X_{A^2}$ extends over the surgery to a $ Z_2$-action on the homotopy sphere and the fixed point set $\cS_{A^2,\mu_0}^{\Z_2} $ is a smooth sphere. Let $ \hat{\mu}_0$ be the induced framing on the quotient section $ \gamma_A=\gamma_{A^2}/\Z_2 $. Then we have a double covering map \[
q_A:\cS_{A^2,\mu_0}\to \cS_{A,\hat{\mu}_0}\]
branched along a smoothly embedded sphere $ K_A:=q_A(\cS_{A^2,\mu_0}^{\Z_2})$.

\begin{definition}\label{def:CS 2-knot}
  Suppose both $ \cS_{A^2,\mu_0}$ and $ \cS_{A,\hat{\mu}_0}$ are diffeomorphic to $ S^4$. $ K_A$ is called a Cappell-Shaneson 2-knot. It's called special if $ \det(I+A)=-1$.
\end{definition}
Now consider \[ A=A_{-3}=
\begin{pmatrix} 0&1&0\\ 0&1&1\\ 1&0&-2 \end{pmatrix}, \qquad \det(I-A)=\det(I+A)=-1. \]
By \cite[Lemma~4.3]{KPT}, $K_{A_{-3}} $ is a special Cappell-Shaneson 2-knot.
Fix an orientation preserving identification $ \cS_{A,\hat{\mu}_0}\cong S^4$, we think of $ K_*:=K_{A_{-3}}$ as a 2-knot in $ S^4$ whose double branched cover $ \Sigma_2(S^4,K_*)$ is also diffeomorphic to $ S^4$.

\section{Topological conjugacy}
Consider the two branched covers \[
q:Y=\Sigma_2(S^4,K_*)\to S^4,\quad p_n:X_n=\Sigma_2(\CP^2,C_n)\to \CP^2.\]
Denote the corresponding deck transformations by $ \tau$ and $ \sigma_n$ and let $ R_n:=\operatorname{Fix}(\sigma_n)$. Note that $ (X_0,\sigma_0,R_0)=(M,s,\Delta)$.
By connected summing along balls at the branch surface, we get an equivariant diffeomorphism \[
(X_n,\sigma_n)\cong (M,s)\# n(Y,\tau).\]
This is the first paragraph of the proof of \cite[Lemma~5.6]{KPT}. 
Indeed in suitable coordinates near a point of the branch surface, the covering map has the form $ (z,w)\mapsto (z,w^2)$, with deck transformation $ (z,w)\mapsto (z,-w)$. The reflection $ (z,w)\mapsto (\bar{z},w)$ gives the gluing map in the connected sum.

Since $ K_*$ is a Cappell-Shaneson 2-knot, we have $ Y\cong S^4$ and therefore each $ X_n$ is diffeomorphic to $ M$.

\begin{lemma}\label{lemma:topo conjugation}
  There is an identification $ X_n\cong M$ and denote the corresponding involution on $ M$ again by $ \sigma_n$. Homologically $ \sigma_n$ interchanges $ A,B\in H_2(M;\Z)$.
  $ C_n$ is topologically ambient isotopic to $ C$ in $ \CP^2$ and $ \sigma_n$ is topologically conjugate to $ s$ in $ M$.
\end{lemma}
\begin{proof}
Note that each connected sum replaces a ball in $M$ by a standard ball. 
We may choose the balls in $M$ so that they are disjoint from
\[
F=S^2\times\{q\}\qquad\text{and}\qquad F'=\{q\}\times S^2, \quad \text{for some }q\in S^2.
\]

Now we would like to construct an orientation-preserving diffeomorphism $ \Phi:X_n\to M$ which is the identity outside of these balls.
It suffices to consider $n=1$. Let $U\subset M$ and $D\subset Y$ be the connected sum balls, and let $\varphi:\partial D\to\partial U$ be the gluing map. Since $\varphi$ is a standard reflection, we have $D\cup_\varphi U\cong S^4$. Choose an orientation-preserving diffeomorphism
\[ g: Y\to D\cup_\varphi U.
\]
By the Palais disc theorem, after an ambient isotopy we may assume that $g$ agrees with the standard inclusion on $D$ and a small collar of its boundary. Restricting $g$ to the complement of $D$ gives a diffeomorphism $ Y_K\setminus\operatorname{int}D\to U$, whose boundary restriction is $\varphi$. Gluing this diffeomorphism to the identity on $M\setminus\operatorname{int}U$ gives the desired identification $X_1\cong M$. The general case follows by repeating this construction for each summand. 

Under this identification, denote the involution on $ M$ also by $ \sigma_n$.
Now $\sigma_n$ agrees with $s$ away from the balls, so it interchanges $F$ and $F'$. The fixed spheres $R_n$ and $\Delta$ differ only inside the balls. Hence $[R_n]=[\Delta]=A+B$.


We compute the fundamental group of the complement of $C_n$. 
Since $ X_n $ is simply-connected, a meridian of $ R_n$ normally generates $ \pi_1(X_n\setminus R_n)$.
Note that $F$ meets $R_n$ transversely in one point. Deleting a small open disk about this point from $F$ gives a disk in $X_n\setminus R_n$ bounded by a meridian. 
So the unbranched double cover
\[X_n\setminus R_n\longrightarrow \CP^2\setminus C_n
\]
is the universal cover, and
\[\pi_1(\CP^2\setminus C_n)\cong\Z/2.\]

Since $ C_n$ only differ with $ C$ inside the summing balls, we have $[C_n]=[C]=2[\CP^1]$. By Conway--Orson \cite[Theorem~1.1]{ConwayOrson-Z2} there is a topological ambient isotopy taking $C_n$ to $C$.
The time-one map $ h$, restricted to the complement $ \CP^2\setminus C_n$, lifts to a homeomorphism $ \tilde{h}$ on $ X_n\setminus R_n$. Now for $x\in R_n$, define $\widetilde h(x)$ to be the unique point of $p_0^{-1}(h(p_n(x)))$.
Suppose $x_i\to x\in R_n$ and take a convergent subsequence $ \tilde{h}(x_{i_k})\to y$. Then $ p_0(y)=hp_n(x)$ and $ y= p_0^{-1}hp_n(x)=\tilde{h}(x)$. Compactness implies that $ \tilde{h}(x_i)\to \tilde{h}(x)$. Therefore $ \tilde{h}$ is a continuous bijection between compact manifolds, hence a homeomorphism. 
By construction $ s\tilde{h}=\tilde{h}\sigma_n$ on the complement $ X_n\setminus R_n$ and therefore on the entire $ X_n$, i.e. $\tilde{h}$ is the topological conjugation we desire.
\end{proof}

\section{The real Seiberg-Witten degree}
In this section, we give a quick introduction to the real Seiberg-Witten degree defined by Miyazawa \cite{Miyazawa}, which we use to distinguish involutions up to smooth conjugation. Here we mostly follow the exposition in \cite{Baraglia-realSW}.
Let $X$ be a closed, oriented, simply connected $4$-manifold and let $\sigma$ be a smooth orientation-preserving involution whose fixed set is a nonempty surface. Write $b_+^{-\sigma}(X)$ for the positive index of the intersection form on the $(-1)$-eigenspace of $\sigma^*$ in $H^2(X;\R)$. 
We assume that $ X$ is spin and $\sign(X)=b_+^{-\sigma}(X)=0$ for simplicity.

\smallskip
\noindent\textbf{Real Seiberg-Witten equations.}
Choose an invariant metric. 
The spin structure gives an antilinear involution $ I$ on the spinor bundles covering $ \sigma$, which makes the spin structure into a real spin$ ^c$ structure $ \mathfrak{s}$ with $ c_1(\mathfrak{s})=0$.
Write the connection on determinant line bundle as $d+2a$, with $a\in i\Omega^1$. Restricting the monopole map to the fixed points of $(a,\psi)\mapsto(-\sigma^*a,I\psi)$ gives the real Seiberg--Witten equations in Coulomb gauge
\begin{equation}\label{eq:realSW}
\mu_{\R}(a,\psi)=\bigl(d^*a,\,d^+a-q(\psi),\,D_a\psi\bigr)=0,
\qquad \sigma^*a=-a,\quad I\psi=\psi.
\end{equation}
Here $D_a$ is the coupled Dirac operator and $\rho(2q(\psi))=(\psi\otimes\psi^*)_0$ under Clifford multiplication $ \rho$.

\smallskip
\noindent\textbf{Absolute real degree.}
Note that $ (0,0)$ is the unique reducible solution. Denote by $ L$ the linearization of $ \mu_\R$ at $ (0,0)$. Then it has real index
\[
\ind_{\R}(L)=\ind_{\C} D_0-b_+^{-\sigma}(X)
=\frac{c_1(\mathfrak{s})^2-\sign(X)}8-b_+^{-\sigma}(X)=0.
\]
Finite-dimensional approximation of $\mu_{\R}$ gives the real Bauer--Furuta map between spheres of equal dimension $ f_{\R}: S^N\to S^N$. Its absolute degree is
\[
\cD(X,\sigma)=|\deg f_{\R}|=|\deg_{\R}(X,\mathfrak{s},I)|,
\]
where $\deg_{\R}(X,\mathfrak{s},I) $ is the notion used in \cite{Miyazawa}.
Varying the invariant metric gives a stable homotopy, and an orientation-preserving smooth conjugacy identifies the real equations. Hence $\cD$ is an invariant of oriented smooth conjugacy.

\smallskip
\noindent\textbf{Positive scalar curvature.}
If the invariant metric has positive scalar curvature, the Weitzenb\"ock formula forces $\psi=0$ and the Lichnerowicz formula gives $\ker D_0=0$. The reducible is therefore the only solution. It is regular and contributes $\pm1$ to the degree \cite[Proposition~1.3(3)]{Baraglia-realSW}. Hence
\begin{equation}\label{eq:psc}
\cD(X,\sigma)=1.
\end{equation}

\noindent\textbf{Equivariant connected sums.}
For sums at points of the fixed surfaces, the real Bauer--Furuta map is the smash product of the two maps up to stable homotopy. If both $ X_1,X_2$ are spin simply-connected and have $ \sign(X)=b_+^{-\sigma}=0$, then their real indices vanish and the real Jacobians are points. So the external cup product in \cite[Theorem~1.11]{Baraglia-realSW} reduces to multiplication on $ H^0(pt;\Z)$ so that we get the following connected sum formula
\begin{equation}\label{eq:product}
\cD(X_1\mathbin{\#}X_2,\sigma_1\mathbin{\#}\sigma_2)
=\cD(X_1,\sigma_1)\,\cD(X_2,\sigma_2).
\end{equation}

\section{Proof of Theorem \ref{thm:main}}

\begin{proof}
  First note that both $ Y$ and $ M$ are spin and simply connected. $ H_2(Y;\Z)=0$ so $ b_+^{-\tau}=0$.
  For the involution $ s$, the anti-invariant subspace of $ H^2(M;\R)$ is spanned by $ \operatorname{PD}(A-B)$. Since $ (A-B)^2=-2<0$, we have $ b_+^{-s}=0$.
  The product metric of two identical round metrics on $ S^2$ is $ s$-invariant and has positive scalar curvature.
  By  \ref{eq:psc}, we have $ \cD(M,s)=1$.  
  For the branched double cover $ Y=\Sigma_2(S^4,K_*)$, Kang-Park-Taniguchi \cite[Corollary~4.16]{KPT} computed the absolute degree to be $ \cD(Y,\tau)=3$. Now by the identification $ X_n\cong M$ in Lemma \ref{lemma:topo conjugation} and the equivariant connected sum formula \ref{eq:product}, we get\[
  \cD(M,\sigma_n)=\cD(M,s)\cD(Y,\tau)^n=3^n.\]
  So they are not conjugate to each other by orientation preserving diffeomorphisms. Again by \ref{eq:psc}, if $ n>0$ then there is no $ \sigma_n$-invariant psc metric.

  The exclusion of orientation reversing conjugation is purely topological. If such a conjugation $ f$ exists between $ \sigma_n,\sigma_m$, we have $ f(R_n)=R_m$. But this implies \[
  2=[R_n]^2=-[R_m]^2=-2,\]
  which is of course impossible.

  The spheres $R_n$ and $\Delta$ have the same homology class. Since $M$ is simply connected, they are homotopic by the Hurewicz theorem. Note $F=S^2\times\{q\}$ is a common transverse sphere for both $ R_n$ and $ \Delta$. Gabai's four-dimensional light bulb theorem \cite[Theorem~1.2]{Gabai-lightbulb} gives a smooth ambient isotopy taking $R_n$ to $\Delta$. Conjugating $\sigma_n$ by the time-one map of this isotopy gives the desired involution.
\end{proof}

\bibliographystyle{amsalpha}
\bibliography{mybib}

\end{document}